\documentclass{amsart}
\usepackage{graphicx} 
\usepackage{amsfonts, amsmath, amssymb, amsthm}
\usepackage{xcolor}
\usepackage{faktor}
\usepackage[all]{xy}
\usepackage{quiver}
\usepackage{MnSymbol}
\usepackage{hyperref}
 
\theoremstyle{plain}
\newtheorem{thm}{Theorem}[section]

\newtheorem{lem}[thm]{Lemma}
\newtheorem{prop}[thm]{Proposition}
\newtheorem{cor}{Corollary}[thm]
\newtheorem{ex}[thm]{Example}

\theoremstyle{definition}
\newtheorem{mydef}[thm]{Definition}

\theoremstyle{remark}
\newtheorem{rem}[thm]{Remark}

\newcommand{\FSz}{\mathcal{F}\mathrm{Sz}}
\newcommand{\Sz}{\mathrm{Sz}}
\newcommand{\RInd}{\mathrm{R}\text{-}\mathrm{Ind}}
\newcommand{\Ind}{\mathrm{Ind}}

\title{On the topology of the space of Szeg\H{o} projections}
\author{Clément Cren, Erfan Rezaei}

\begin{document}

\begin{abstract}
    Szeg\H{o} projectors are a certain kind of operators generalizing the projection onto \(L^2\)-holomorphic sections of a complex vector bundle. The space of such projectors is known to have an infinite number of connected components, parameterized by the integers. In this note, we compute the homotopy groups of these connected components.
\end{abstract}
\maketitle

\section{Introduction}

Given the boundary \(X\) of a strongly pseudoconvex complex manifold (e.g. the unit ball in \(\mathbb{C}^n\)), one can consider the Szegő projection. This projection is the orthogonal projection from \(L^2(X)\) onto the subspace of functions which are the boundary values of \(L^2\)-holomorphic functions on the interior of the manifold \cite{BdMSjostrand}. This type of projections appear in the construction of Toeplitz operators \cite{BdMGuillemin}, which play an important role in index theory \cite{BdMIndex} and geometric quantization \cite{BordemannMeinrenkenSchlichenmaier,GuilleminToeplitzQuant,MaMarinescu}.

These projections have been generalized to contact manifolds, where they essentially depend on a choice of complex structure on the contact distribution, which is compatible with its symplectic structure. We denote by \(\Sz(X)\) the set of such projection for a contact manifold \(X\). Recently these projections have been generalized to the context of families of contact manifolds \cite{CrenRezaei}, and certain groupoids arising from symplectic algebroids \cite{CrenLescureMohsen}. In this larger context, there are obstructions to the existence of such projections. In the case of a contact fibration, one can understand continuous families of Szegő projections on the fibers as continuous sections of a certain fiber bundle, whose fibers are modeled on \(\Sz(X)\). A natural idea to understand the obstruction for these families to exist, is to understand the topology of \(\Sz(X)\). 

It is known since the work of Epstein and Melrose \cite{EpsteinMelroseContactdegree} that the space \(\Sz(X)\) is disconnected. Given two Szegő projections \(S,S'\), one can define their relative index as:
\[\RInd(S,S') := \mathrm{Ind}\left(S'S \colon \mathrm{Im}(S) \to \mathrm{Im}(S')\right) \in \mathbb{Z}.\]
The Szegő projections \(S,S'\) are in the same connected component if and only if \(\RInd(S,S') = 0\). Adding a finite rank projection to a Szegő projection still give a Szegő projection. Fixing a basepoint then identifies the connected components of \(\Sz(X)\) with \(\mathbb{Z}\).

In this note, we compute all the homotopy groups of the space \(\Sz(X)\) of Szegő projections. We show that the odd ones vanish and that the even ones are isomorphic to \(\mathbb{Z}\) (Theorem \ref{Thm:Full topology Szegő}). The principal symbol of a Szegő projection is essentially given by a complex structure on the contact distribution, compatible with its symplectic structure. Using this, we construct a fibration with total space \(\Sz(X)\) and base the set of such complex structures. We analyse the structure of the fiber and show that it is weakly homotopy equivalent to \(\mathbb{Z}\times BU\) where \(BU\) is the classifying space of the infinite unitary group (Theorem \ref{Theorem: Infinity Szego is BU} and Proposition \ref{Proposition: Weak homotopy equivalence}). As a contrast to the non-trivial topology of \(\Sz(X)\), we show that the larger set of formal Szegő projections is contractible, slightly extending a result of \cite{EpsteinMelroseUnpublished} where it was shown that this space was connected and simply connected (our proof is however very similar to \cite[Lemma 33]{EpsteinMelroseUnpublished}).

We start by introducing some properties of the Heisenberg calculus in Section \ref{Section: Heisenberg calculus}, a natural framework in which one can define Szegő projections. We define the Szegő projections and formal Szegő projections in Section \ref{Section: Szegő projections}. We also show in that section that the space of formal Szegő projections is contractible. In Section \ref{Section: Topology Szegő fixed complex structure} we analyse the topology of the space of Szegő projections who have a fixed complex structure corresponding to their principal symbol, proving Theorem \ref{Theorem: Infinity Szego is BU} and Proposition \ref{Proposition: Weak homotopy equivalence}. Finally in Section \ref{Section: Topology space Szegő projections} we show that \(\Sz(X)\) has the structure of a fiber bundle over a contractible space (Theorem \ref{Theorem: Fibration Szego}) and compute its homotopy groups in Theorem \ref{Thm:Full topology Szegő}.

\section{Heisenberg calculus on contact manifolds}\label{Section: Heisenberg calculus}

The goal of this section is to introduce the Heisenberg pseudodifferential calculus on a contact manifold. There is a lot of literature on this subject so we won't introduce the objects precisely and refer to references for more precise statements. The only thing needed in this paper are the formal properties of the calculus (principal symbols, asymptotic completeness, continuity, stability under holomorphic functional calculus...). The reader interested in more details can check \cite{BealsGreiner, DaveHallerBGG, EpsteinMelroseContactdegree, Taylor,vanErpYuncken} and the references therein.

In this paper, we will consider compact contact manifolds, i.e. smooth odd-dimensional compact manifolds \(X^{2n+1}\) endowed with a one-form \(\theta \in \Omega^1(X)\) satisfying \(\theta \wedge (\mathrm{d}\theta)^{\wedge n}\) nowhere vanishing. Equivalently, if we define the contact distribution \(H := \ker(\theta)\), then \((X,\theta)\) is a contact manifold if and only if \(\mathrm{d}\theta\) is non-degenerate on \(H\).

Contact manifolds are often considered with only the data of \(X\) and \(H\), the form \(\theta\) being extra data. It is always possible to find such a form locally. Globally, it requires the contact structure to be co-oriented, that is \(\faktor{TM}{H}\) is a trivial line bundle. 

Our goal here is to study Szegő projections. As we will see below, their definition requires a co-orientation of the contact structure. For this reason we fix a global contact form as part of the data of a contact manifold. We will always denote by \(H\) the corresponding distribution of hyperplanes on \(X\).

We now endow the differential operators on \(X\) with a new notion of order. We still consider vector fields tangent to \(H\) as order \(1\), but now the others are considered to have order \(2\). By taking products this defines a new notion of order for all the differential operators on \(X\).

The principal part of an operator (i.e. the highest order terms for the order described above) are homogeneous for a new type of dilation. We will identify \(TX = H \oplus \mathbb{R}\), where the trivial line bundle summand is directed by the Reeb vector field. The Reeb vector field is the unique vector field \(R\in \mathfrak{X}(X)\) such that \(\iota_R\theta = 1, \iota_R\mathrm{d}\theta = 0\). We define the inhomogeneous dilations \((\delta_{\lambda})_{\lambda >0}\) as 
\begin{align*}
    \delta_{\lambda} \colon TX &\to TX \\
     (u,t) &\mapsto (\lambda u,\lambda^2t).
\end{align*}

The class of differential operators can be enlarged to a class of pseudodifferential operators that will contain parametrices for operators that satisfy a certain ellipticity condition. These operators are continuous linear operators on \(C^{\infty}(X)\). The Schwartz kernel of these operators are distributions on \(X \times X\) that have their singular support contained in the diagonal. Near the diagonal, their Fourier transform admit a polyhomogeneous expansion with respect to the dilations \(\delta_{\lambda}, \lambda >0\). This expansion is not canonical and depends on local charts of \(X\). One can then locally define a space of polyhomogeneous symbols using Hörmander type estimates, and endow it with a natural Fréchet structure (see for instance \cite[Theorem 3.4]{FermanianFischer} and use the trick from Section 2 of \cite{LescurePaycha} to adapt it to polyhomogeneous symbols). If we denote the space of order \(m\) such symbols on an open chart \(U \subset X\) by \(S^m(U)\) and fix a covering by open charts \(X = \cup_{1\leq j\leq N} U_j\) then we have:
\[\Psi^m_H(X) = \sum_{j=1}^N S^m(U_j) + C^{\infty}(X\times X).\]
Here the space \(C^{\infty}(X\times X)\) corresponds to the kernels of smoothing operators (more on that below). We can then put a Fréchet structure on \(\Psi^m_H(X)\) using the ones of each individual spaces that compose it. More precisely, we can fix an open set \(\Omega \subset X \times X\) that does not intersect the diagonal and such that \(\Omega\) and the sets \(U_j\times U_j, 1\leq j\leq N\) form a covering of \(X\times X\). We can then take the semi-norms of \(S^m(U_j)\) and of \(C^{\infty}(\Omega)\) to obtain a Fréchet structure on \(\Psi^m_H(X)\). The corresponding topology does not depend on the choice of covering.

\begin{rem}
    In the classical calculus, this Fréchet structure is described for instance in \cite{KontsevichVishikUnpublished}
\end{rem}

The highest order term in the expansion into polyhomogeneous terms is the principal symbol of the operator. More precisely, let us denote by \(\Psi^k_H(X)\) the pseudodifferential operators of order \(k\) on \(X\). The principal symbol is a map:
\[\sigma^k_H\colon \Psi^k_H(X) \to \Sigma^k(T^*X)\]
where
\[\Sigma^k(T^*X) = \{f \in C^{\infty}(T^*X\setminus X), \forall \lambda > 0, \delta_{\lambda}^*f = \lambda^kf\}.\]

The principal symbol map gives the exact sequence:
\begin{equation}\label{Equation: Symbol exact sequence.}
    \xymatrix{0 \ar[r] & \Psi^{k-1}_H(X) \ar[r] & \Psi^k_H(X) \ar[r] & \Sigma^k(T^*X) \ar[r] & 0.}
\end{equation}

The principal symbol of the composition of two operators is given by the Moyal-Weyl product (see e.g. \cite[Theorem 14.1]{BealsGreiner}). If \(P \in \Psi^k_H(X), Q \in \Psi^{\ell}_H(X)\) then for \((\xi,\eta) \in H^* \oplus \mathbb{R}\) we have when \(\eta \neq 0\):
\[\sigma^{k+\ell}_H(P\circ Q)(\xi,\eta) = \frac{1}{(\pi\eta)^{2n}}\iint_{\xi',\xi''\in H^*} e^{\frac{\mathrm{i}}{\eta} \mathrm{d}\theta(\xi',\xi'')}\sigma^k_H(P)(\xi+\xi',\eta)\sigma^{\ell}_H(\xi+\xi'',\eta) \mathrm{d}\xi'\mathrm{d}\xi''.\]
For \(\eta = 0\) we have 
\(\sigma^{k+\ell}_H(P\circ Q)(\xi,0) = \sigma^k_H(P)(\xi,0)\sigma^{\ell}_H(\xi,0).\)
One can check that this product of two homogeneous function is indeed linear, smooth on \(T^*X \setminus X\) (this can be proved using the stationary phase lemma) and homogeneous of degree \(k+\ell\) (for a product of elements of degree \(k\) and \(\ell\) respectively as above). We will write \(\sharp\) the product described above so that \(\sharp \colon \Sigma^k(T^*X) \times \Sigma^{\ell}(T^*X) \to \Sigma^{k+\ell}(T^*X)\) and with \(P,Q\) as above we have:
\[\sigma^{k+\ell}_H(PQ) = \sigma^k_H(P)\sharp\sigma^{\ell}(Q).\]

\begin{ex}
    The constant function equal to \(1\) is an element of \(\Sigma^0(T^*X)\). It is the identity element for the product \(\sharp\). This is an immediate consequence of the fact that this function is the principal symbol of  the identity map \(\mathrm{Id}_{C^{\infty}(X)} \in \Psi^0_H(X)\).
\end{ex}

We can extend the previous properties to operators of order \(-\infty\). They can be seen at the intersection of all the spaces \(\Psi^k_H(X), k \in \mathbb{Z}\). The kernels of those operators are smooth on \(X\times X\) \cite[Corollary 53]{vanErpYuncken}. They are therefore smoothing, if \(P \in \Psi^{-\infty}_H(X)\) and \(u \in \mathcal{D}'(X)\) then \(Pu \in C^{\infty}(X)\). 

\begin{ex}
    All finite rank operators on \(L^2(X)\) with image in \(C^{\infty}(X)\) are smoothing.
\end{ex}

\begin{rem}
    The idea of the classical pseudodifferential calculus is to microlocally identify our manifold with an open set of \(\mathbb{R}^n\) (and so the cotangent bundle with \(\mathbb{R}^n \times \mathbb{R}^n\)) where we can use the usual tools of harmonic analysis (i.e. the Fourier transform). In the case of the Heisenberg calculus on contact manifolds, we can use Darboux coordinates to go back to an open set of the Heisenberg group with its canonical left-invariant contact distribution. In that setting, the harmonic analysis tools use the group structure of the Heisenberg group. The convolution product of functions induced by this group structure explains the formula for the symbol of a composition of two operators. In particular, the two different cases for the product (\(\eta \neq 0\) and \(\eta =0\) in the notations above) correspond to the two different types of irreducible representations of the Heisenberg group. When \(\eta \neq 0\) we are using infinite dimensional representations of the Heisenberg group, which reflect its non-commutativity. In contrast, for \(\eta =0\), we are using characters of the group, which explains the commutativity of the product on this subset of the cotangent bundle. This point of view of using the harmonic analysis on the Heisenberg group is the one used in the references indicated above.
\end{rem}

\begin{thm}[\cite{vanErpYuncken}]\label{Theorem: Asymptotic completeness}
    Let \(n_k \in \mathbb{Z}\) be a sequence of integers decreasing to \(-\infty\), and \(P_k \in \Psi^{n_k}_H(X), k\in \mathbb{N}\), a sequence of operators of corresponding order. There exists an operator \(P \in \Psi^{n_0}_H(X)\) with 
    \[\forall K \in \mathbb{N}, P - \sum_{k=0}^{K-1} P_k \in \Psi^{n_K}_H(X).\]
    Such an operator is unique up to a smoothing operator.
\end{thm}
\begin{proof}
    See \cite[Theorem 59]{vanErpYuncken}.
\end{proof}

\begin{mydef}
    A symbol \(a \in \Sigma^k(T^*X)\) is called H-elliptic if there exists a symbol \(b \in \Sigma^{-k}(T^*X)\) such that \(a\sharp b = b\sharp a = 1\), i.e. if \(a\) is invertible for the product \(\sharp\).

    An operator \(A \in \Psi^k_H(X)\) is called H-elliptic if its principal symbol \(\sigma^k_H(A)\) is H-elliptic.
\end{mydef}

\begin{thm}
    An operator \(A \in \Psi^k_H(X)\) is H-elliptic if and only if it admits a parametrix in \(\Psi^{-k}_H(X)\). That is, there exists \(B \in \Psi^{-k}(X)\) with \(AB-\mathrm{Id}, BA-\mathrm{Id} \in \Psi^{-\infty}_H(X)\).
\end{thm}

\begin{proof}
    If \(A\) has a parametrix \(B \in \Psi^{-k}_H(X)\) then the principal symbol of \(B\) is an inverse for the principal symbol of \(A\).

    Conversely, assume that \(\sigma^k_H(A)\) has an inverse \(b\in \Psi^{-k}_H(X)\). Let \(B_0 \in \Psi^{-k}_H(X)\) be any operator whose principal symbol is equal to \(b\). By construction both \(R_0 := \mathrm{Id}-AB_0\) and \(R_1 := \mathrm{Id}-B_0A\) are elements of  \(\Psi^{-1}_H(X)\). We can apply Theorem \ref{Theorem: Asymptotic completeness} to the sequences \((R_0^k)_{k\in \mathbb{N}}\) and \((R_1^k)_{k\in \mathbb{N}}\) to obtain operators \(Q_0,Q_1 \in \Psi^0_H(X)\) respectively. The operator \(Q_1B_0Q_0 \in \Psi^{-k}_H(X)\) is then a parametrix for \(A\).
\end{proof}

\begin{cor}
    If an operator \(P \in \Psi^k_H(X)\) is H-elliptic then it is hypoelliptic, i.e. if \(u \in \mathcal{D}'(X)\) satisfies \(Pu \in C^{\infty}(X)\) then \(u\in C^{\infty}(X)\) as well.
\end{cor}

\begin{proof}
    Let \(P, u\) be as in above. Let \(Q \in \Psi^{-k}_H(X)\) be a parametrix for \(P\), then \(QP-\mathrm{Id}\) is smoothing. We can write
    \[u = QPu + (QP-\mathrm{Id})u.\]
    We know that \(Pu \in C^{\infty}(X)\) by assumption, so \(QPu \in C^{\infty}(X)\) as well. Since \(QP-\mathrm{Id}\) is smoothing then \((QP-\mathrm{Id})u \in C^{\infty}(X)\) and thus \(u\in C^{\infty}(X)\).
\end{proof}

The next result shows the continuity properties of Heisenberg pseudodifferential operators on \(L^2(X)\).

\begin{thm}\label{Theorem: mapping properties}
    Let \(X\) be a compact contact manifold.
    \begin{itemize}
        \item Operators in \(\Psi^0_H(X)\) extend to bounded operators on \(L^2(X)\).
        \item Operators in \(\Psi^{-1}_H(X)\) extend to compact operators on \(L^2(X)\).
    \end{itemize}
\end{thm}
\begin{proof}
    See e.g. \cite[Proposition 3.7]{DaveHallerBGG}.
\end{proof}

Given a pseudodifferential operator \(P \in \Psi^k_H(X)\), we can consider its formal adjoint, whose kernel \(P^*\) is defined by \(P^*(x,y) = \overline{P(y,x)}\). We have \(P^* \in \Psi^k_H(X)\). In the case where \(k\leq 0\), the operator \(P^*\) extends to the adjoint of \(P\) as bounded operators on \(L^2(X)\).

We will do a slight abuse of notation and not distinguish between a pseudodifferential operator of non-positive order, which is a priori a map on \(C^{\infty}(X)\), and it's continuous extension to an operator on \(L^2(X)\). Let \(\overline{\Psi^0_H}(X) \subset \mathcal{B}(L^2(X))\) be the closure of the algebra \(\Psi^0_H(X)\) for the operator norm, this is a \(C^*\)-algebra. The closure of \(\Psi^{-1}_H(X)\) is the algebra of compact operators \(\mathcal{K}(L^2(X))\). If we denote by \(\Sigma(T^*X)\) the quotient algebra, we have an exact sequence similar to \ref{Equation: Symbol exact sequence.}:

\begin{equation}\label{Equation: Pseudodiff symbols Cstar}
    \xymatrix{0 \ar[r] & \mathcal{K}(L^2(X)) \ar[r] & \overline{\Psi^0_H}(X) \ar[r] & \Sigma(T^*X) \ar[r] & 0.}
\end{equation}

The inclusion map \(\Psi^0_H(X) \hookrightarrow \overline{\Psi^0_H}(X)\) induces a map:
\[\Sigma^0(T^*X) \to \Sigma(T^*X).\]
It can be shown (see e.g. that this map is injective with dense image, i.e. that \(\Sigma(T^*X)\) is a completion of the algebra of order zero principal symbols. We will thus also denote by \(\sigma^0_H\) the quotient map \(\overline{\Psi^0_H}(X) \to \Sigma(T^*X)\).

The next result will be used to show for instance, that spectral projection of elements in \(\Psi^0_H(X)\) are still pseudodifferential operators. We did not find an explicit reference for this result so we included a detailed proof. The ideas however, are very similar to \cite{DaveHallerBGG} (e.g. Corollary 3.12). In particular, the proof works more generally on filtered manifolds (which is the setting of \cite{DaveHallerBGG}).

\begin{thm}\label{Theorem: Holomorphic functional calculus}
    The algebra \(\Psi^0_H(X)\) is stable under holomorphic functional calculus. That is, if \(P \in \Psi^0_H(X)\) and \(f\) is a holomorphic function on a neighborhood of the spectrum of \(P\), then \(f(P) \in \Psi^0_H(X)\).
\end{thm}

\begin{proof}
    Using Cauchy's formula, it is enough to prove that if \(P\in \Psi^0_H(X)\) is invertible, then \(P^{-1} \in \Psi^0_H(X)\), as the integral used in the formula would then converge in \(\Psi^0_H(X)\).

    Let thus \(P\in \Psi^0_H(X)\) be invertible as a bounded operator on \(L^2(X)\). Then its inverse is an element of \(\overline{\Psi^0_H}(X)\) (\(C^*\)-algebras are holomorphically closed, as they are stable under continuous functional calculus). By multiplicativity of the principal symbol, this shows that \(\sigma^0_H(P) \in \Sigma^0(T^*X)\) is invertible in \(\Sigma(T^*X)\). Now using \cite[Theorem 5.1]{CGGP} (more precisely, its extension for to contact manifolds, i.e. \cite[Theorem 3.3.10]{Ponge}), we get \(\sigma^0_H(P^{-1}) = \sigma^0_H(P)^{-1} \in \Sigma^0(T^*X)\). This shows that \(P\) is H-elliptic. Consider then \(Q \in \Psi^0_H(X)\) a parametrix. The operator \(Q\) itself is Fredholm as it admits \(P\) as parametrix. Therefore \(\ker(Q)\) is finite dimensional and the orthogonal projector on \(L^2(X)\) onto \(\ker(Q)\) is a smoothing operator. Replacing \(Q\) by \(Q + \mathrm{pr}^{\perp}_{\ker(Q)}\) we can assume that \(Q\) is injective. Since \(P\) is invertible we have \(\Ind(P) = 0\). But since \(Q\) is a parametrix for \(P\), in particular an inverse modulo compact operators, we have \(\Ind(Q) = -\Ind(P) = 0\).

    Let \(G = PQ \in \Psi^0_H(X)\). By construction \(G-\mathrm{Id}\) is smoothing. We can thus see \(G\) as a continuous, Fredholm operator on the Sobolev spaces \(H^s(X), s \in \mathbb{R}\). If \(f \in H^s(X)\) satisfies \(Gf = 0\), then \(f \in C^{\infty}(X)\) by hypoellipticity of \(G\). Since \(G\) is injective on smooth functions (as both \(P\) and \(Q\) are) then \(f =0\). Consequently \(G\), as an operator on \(H^s(X)\) is Fredholm of index zero and injective, it is thus invertible. This gives a collection of maps 
    \[G^{-1} \colon H^s(X) \to H^s(X)\]
    compatible with the Sobolev embeddings. Consequently we have constructed the inverse map:
    \[G^{-1} \colon C^{\infty}(X) \to C^{\infty}(X).\]
    We have \(G^{-1} - \mathrm{Id} = -G^{-1}(G - \mathrm{Id})\). Since \(G-\mathrm{Id}\) is smoothing we have \(G^{-1} - \mathrm{Id}\) smoothing as well. Finally we obtain that \(G^{-1} \in \Psi^0_H(X)\). But by construction \(P^{-1} = QG^{-1} \in \Psi^0_H(X)\).
\end{proof}

\begin{rem}
        The same proof works for more general filtered manifolds like considered in e.g. \cite{vanErpYuncken,DaveHallerBGG}, as \cite[Theorem 5.1]{CGGP} applies to the principal symbol in this more general setting as well. The same proof also applies to operators of positive order if they are assumed to be H-elliptic (this is not automatic anymore). In this unbounded situation, the proof that \(\ker(Q)\) is finite dimensional relies on an Arzelà-Ascoli type of argument (see for instance \cite[Corollary 2.8]{DaveHallerBGG}).
\end{rem}

\begin{rem}
    If we assume that \(P \in \Psi^0_H(X)\) to be self-adjoint, one also gets that \(f(P) \in \Psi^0_H(X)\) for any \(f\) smooth with compact support. This can be shown by using the Helffer-Sjöstrand formula \cite{HelfferSjostrand}:
    \[f(P) = -\frac{1}{\pi}\int_{\mathbb{C}} \overline{\partial}\tilde{f}(z)(z-P)^{-1}\mathrm{d}z.\]
    Here \(\tilde{f}\) is an almost-analytic extension of \(f\) over \(\mathbb{C}\). This approach is for instance considered in \cite{FischerMikkelsen} to get a similar result as Theorem \ref{Theorem: Holomorphic functional calculus} in a semi-classical setting.
\end{rem}

\section{Szegő projections and formal Szegő projections}\label{Section: Szegő projections}

Let \((X,\theta)\) be a compact contact manifold of dimension \(2n+1\). In this section, we recall the construction of Szegő projections and formal Szegő projections on \(X\) following \cite{EpsteinMelroseContactdegree}. The Szegő projections are certain self-adjoint projections in \(\Psi^0_H(X)\) that have infinite dimensional kernel and image on \(L^2(X)\). This means that if \(S\) is such a projection, then neither \(S\) nor \(\mathrm{Id}- S\) can be compact. In particular, this forces \(\sigma^0_H(S) \notin \{0,1\}\) despite being a projection. The non-commutativity of the product \(\sharp\) can help produce such principal symbols. We can then use the abstract properties of the calculus to construct the corresponding operators.

Recall that the form \(\mathrm{d}\theta\) is symplectic on the contact distribution \(H = \ker(\theta)\). We say that a complex structure \(J \colon H \to H\) (a bundle map with \(J^2 = -\mathrm{Id}_H\) is compatible with \(\mathrm{d}\theta\) if \(\mathrm{d}\theta(J\cdot,J\cdot) = \mathrm{d}\theta\) and \(\mathrm{d}\theta(J\cdot,\cdot)\) is a metric on \(H\).  We denote this space by \(\mathcal{J}(H)\) and endow it with the compact-open topology.

\begin{prop}
    The space \(\mathcal{J}(H)\) is contractible.
\end{prop}
\begin{proof}
    Let \(\mathrm{Riem}(H)\) be the space of metrics on \(H\) (also endowed with the compact open topology). We have a continuous map 
    \begin{align*}
        \mathcal{J}(H) &\to \mathrm{Riem}(H) \\
        J &\mapsto g_J = \mathrm{d}\theta(J\cdot,\cdot).
    \end{align*}
    Conversely, if \(g \in \mathrm{Riem}(H)\), we can construct a compatible complex structure the following way. Let \(g\in \mathrm{Riem}(H)\), by duality, there is a bundle map \(A \colon H \to H\) such that \(\mathrm{d}\theta(A\cdot,\cdot) = g\). By symmetry of \(g\) and anti-symmetry of \(\mathrm{d}\theta\), we get that \(A\) is skew-adjoint for \(g\). If we take the polar decomposition \(A = (AA^*)^{1/2}J_g\) then the map \(J_g\) is orthogonal and skew-adjoint for \(g\), it is thus a complex structure. One can check that \(J \in \mathcal{J}(H)\), thus defining a map
    \begin{align*}
        \mathrm{Riem}(H) &\to \mathcal{J}(H) \\
        g &\mapsto J_g.
    \end{align*}
    We have the relation \(J_{g_J} = J\) for every \(J \in \mathcal{J}(H)\) but the converse does not hold in general (as not every metric is of the form \(g_J\)). Nevertheless, since \(\mathrm{Riem}(H)\) is contractible (it is convex) then so is \(\mathcal{J}(H)\).
\end{proof}

\begin{mydef}
    Let \(J \in \mathcal{J}(H)\) be a compatible almost complex structure. The ground state projection associated to \(J\) is the symbol \(s_J \in \Sigma^0(T^*X)\) defined by
    \[s_J\colon (x,\xi,\eta) \mapsto \begin{cases}
        2^{n}\exp\left(-\frac{\omega(J\xi,\xi)}{\eta}\right), \quad\eta>0 \\
        0, \quad \eta \leq 0.
    \end{cases}\]
\end{mydef}

\begin{prop}
    The symbol \(s_J\) is a projection, that is \(s_J \sharp s_J = s_J\).    
\end{prop}
\begin{proof}
    The computation can be done fiberwise on \(T^*X\) so we will fix a base-point \(x\in X\) and do the computations on \(T^*_xX\). We will omit the \(x\) from the notations below. We denote by \(|\cdot|\) the norm on \(H^*\) associated to the inner product \(\mathrm{d}\theta(J\cdot,\cdot)\) on \(H\). Let \((\xi,\eta) \in T^*X \cong H^*\oplus H^{\perp}\) (the identification is given by the contact form \(\theta\). The product at \((\xi,\eta)\) only depends on values of \(s_J\) on the hyperplane \(H^*\times \{\eta\}\) so we can assume \(\eta > 0\) (the result is trivial otherwise). The formula for the product reads
    \begin{align*}
        s_J\sharp s_J(\xi,\eta) &= \left(\frac{2}{\pi\eta}\right)^{2n}\iint_{\xi',\xi''\in H^*} \exp\left(-\frac{1}{\eta}\left(|\xi+\xi'|^2 + |\xi + \xi''|^2 + 2\mathrm{i}\mathrm{d}\theta(\xi',\xi'')\right)\right) \mathrm{d}\xi'\mathrm{d}\xi''.
    \end{align*}
    We first compute the integral in the \(\xi'\) variable so we fix \(\xi''\in H^*\). The computation is then the Fourier transform of a Gaussian function.
    \begin{small}
    \begin{align*}
        \int \exp\left(-\frac{1}{\eta}\left(|\xi+\xi'|^2 \! + \!2\mathrm{i}\mathrm{d}\theta(\xi',\xi'')\right)\right)\mathrm{d}\xi' &= e^{-\frac{2\mathrm{i}}{\eta}\mathrm{d}\theta(\xi,\xi'')}\int \exp\left(-\frac{1}{\eta}\left(|v|^2 + 2\mathrm{i}\mathrm{d}\theta(v,\xi'')\right)\right)\mathrm{d}v \\
        &= (\pi\eta)^n \exp\left(-\frac{1}{\eta}\left(|\xi''|^2 + 2\mathrm{i}\mathrm{d}\theta(\xi,\xi'')\right)\right).
    \end{align*}
    \end{small}
    We then get
    \begin{align*}
        s_J\sharp s_J(\xi,\eta) &= \frac{2^{2n}}{(\pi\eta)^n}\int \exp\left(-\frac{1}{\eta}\left(|\xi +\xi''|^2 + |\xi''|^2 +2\mathrm{i}\mathrm{d}\theta(\xi,\xi'')\right)\right)\mathrm{d}\xi'' \\
        &= \frac{2^{2n}}{(\pi\eta)^n} e^{-\frac{|\xi|^2}{2\eta}}\int\exp\left(-\frac{1}{\eta}\left(|\sqrt{2}\xi'' +\xi/\sqrt{2}|^2 +2\mathrm{i}\mathrm{d}\theta(\xi,\xi'')\right)\right)\mathrm{d}\xi'' \\
        &= \left(\frac{2}{\pi\eta}\right)^n e^{-\frac{|\xi|^2}{2\eta}}\int \exp\left(-\frac{1}{\eta}\left(|w|^2 + \sqrt{2}\mathrm{i}\mathrm{d}\theta(\xi,w)\right)\right)\mathrm{d}w \\
        &= 2^n \exp\left(-\frac{|\xi|^2}{2\eta} -\frac{\eta}{4}\left|\frac{\sqrt{2}\xi}{\eta} \right|^2\right) \\
        &= 2^n\exp\left(-\frac{|\xi|^2}{\eta}\right) \\
        &= s_J(\xi,\eta).
    \end{align*}
    Therefore \(s_J\) is a projection.
\end{proof}

\begin{rem}
    Not all the projections in \(\Sigma^0(T^*X)\) are of the form \(s_J\). One interesting property of the projection \(s_J\) is that if \(p \in \Sigma^0(T^*X)\) then \(s_Jps_J\) is of the form \(fs_J\) for some \(f\in C^{\infty}(X)\). This corresponds to the fact that, in the (positive) infinite dimensional representations of the Heisenberg groups that one can attach to \(X\), the projection \(s_J\) has rank one (and it vanishes on all the other representations). The image of that projection is also a particular kind of subspace in the image of that representation, see e.g. \cite{CrenLescureMohsen}.
\end{rem}

\begin{mydef}
    A Szegő projection is an operator \(S \in \Psi^0_H(X)\) such that \(S^2 = S = S^*\) and \(\sigma^0_H(S) = s_J\) for some \(J \in \mathcal{J}(H)\). We denote by \(\Sz(X) \subset \Psi^0_H(X)\) the space of Szegő projections. 
\end{mydef}

\begin{prop}
    Szegő projections exist. More precisely, for every \(J \in \mathcal{J}(H)\) there exists \(S \in \Sz(X)\) with \(\sigma^0_H(S) = s_J\).
\end{prop}

\begin{proof}
    Let \(J \in \mathcal{J}(H)\). By surjectivity of \(\sigma^0_H\), let us consider \(P \in \Psi^0_H(X)\) with \(\sigma^0_H(P) = s_J\). Replacing \(P\) by its self-adjoint part we may assume it is self-adjoint (this will not change its principal symbol). The operator \(P\) is not necessarily a projection, but since its principal symbol is, then \(P^2-P \in \Psi^{-1}_H(X)\) and is thus compact. This shows that the spectrum of \(P\) is discrete away from \(0\) and \(1\). Let \(\lambda \in (0,1)\setminus \mathrm{Sp}(P)\), the indicator function \(\chi_{[\lambda,+\infty)}\) coincides with a holomorphic function on the spectrum of \(P\). Therefore we can consider \(S = \chi_{[\lambda,+\infty)}(P)\). By Theorem \ref{Theorem: Holomorphic functional calculus}, we have \(S \in \Psi^0_H(X)\). Moreover, by construction \(S^2 = S = S^*\) and \(\sigma^0_H(S) = \chi_{[\lambda,+\infty)}(s_J) = s_J\) since \(s_J\) is a projection. The operator \(S\) is therefore a Szegő projection with principal symbol \(s_J\).
\end{proof}

We recall a result from \cite{EpsteinMelroseContactdegree}, allowing to distinguish the connected components of \(\Sz(X)\). To do that, we need the notion of relative index. 

Let \(J,J' \in \mathcal{J}(H)\) be two compatible complex structures. A simple computation shows that \(s_Js_{J'}\) is an isomorphism from the image of \(s_{J'}\) to the image of \(s_J\). Consequently, if \(S,S' \in \Sz(X)\) have symbols \(s_j\) and \(s_{J'}\) respectively, then \(SS' \colon \mathrm{im}(S') \to \mathrm{im}(S)\) is a Fredholm operator. We can thus define the relative index as:
\[\RInd(S,S') = \mathrm{Ind}\left(SS' \colon \mathrm{im}(S') \to \mathrm{im}(S)\right).\]
One can easily show that if \(S'' \in \Sz(X)\) is another Szegő projection, one has the cocycle relation
\[\RInd(S,S'') = \RInd(S,S') + \RInd(S',S'').\]

It is shown in \cite{EpsteinMelroseContactdegree}, that given \(S,S' \in \Sz(X)\), one can deform one of them through isotopies in \(\Sz(X)\) so that \(S\) and \(S'\) then differ by a finite rank projection. If for instance, after such a deformation, \(S = S' + P\) with \(P\) a finite rank projection, then \(\RInd(S,S') = \mathrm{rk}(P)\) (and likewise if the roles of \(S\) and \(S'\) are reversed, using \(\RInd(S',S) = -\RInd(S,S')\)).

\begin{thm}[\cite{EpsteinMelroseContactdegree}]
    Two Szegő projections \(S,S'\) are in the same connected component of \(\Sz(X)\) if and only if their relative index vanishes, i.e. \(\RInd(S,S') = 0\). Consequently, if we fix a Szegő projection \(S\), we get a bijection between \(\pi_0(\Sz(X);S)\) and \(\mathbb{Z}\) with the relative index.
\end{thm}
\begin{proof}
    See \cite[Proposition 2]{EpsteinMelroseContactdegree}. We do not recall the proof here as the arguments are similar to those used below to compute the other homotopy groups.
\end{proof}

This result, and ours below on the higher homotopy groups, show that the space \(\Sz(X)\) has a non-trivial topology. By contrast, we show that the space of \emph{formal} Szegő projections is contractible. It is proved in \cite{EpsteinMelroseUnpublished} that it is simply connected and the proof we present is an extension of the one in \cite{EpsteinMelroseUnpublished}. This contractibility explains why in some geometric situation, it can be easier to resort to such families of operators instead, as their existence is much easier to prove (compare with \cite{CrenRezaei,CrenLescureMohsen}). 

\begin{mydef}
    A formal Szegő projection is an operator \(S \in \Psi^0_H(X)\) whose principal symbol is a ground state projection \(s_J\) and such that \(S^2 -S \in \Psi^{-\infty}_H(X)\). We denote by \(\FSz(X) \subset \Psi^0_H(X)\) the space of such operators.
\end{mydef}

We have the inclusion \(\Sz(X) \subset \FSz(X)\) so in particular \(\FSz(X)\) is not empty.
 
\begin{prop}\label{Prop: Formal Szegő contractible.}
    Let \(X\) be a contact manifold. The space \(\FSz(X)\) is contractible.
\end{prop}

\begin{proof}
    Let \(A\) be a topological space (e.g. \(\FSz(X)\) itself) and consider a continuous map \(F\colon A \to \FSz(X)\). We want to show that \(F\) is homotopic to a constant map. The space \(\mathcal{J}(H)\) is contractible so \(\sigma^0_H\circ F\) is homotopic to a constant map. We fix a lift \(H \colon A\times [0;1]\to \Psi^0_H(X)\) of this homotopy, i.e. \(\sigma^0_H\circ H\) is a homotopy between \(\sigma^0_H \circ F\) and a constant map through ground state projections. 

    The operators in the image of \(H\) are not yet formal Szegő projections, however they all satisfy \(H(a,t)^2 - H(a,t) \in \Psi^{-1}_H(X)\). Define inductively \(H_n \colon A\times [0;1]\to \Psi^0_H(X), n\geq 0\)  by
    \begin{align*}
        H_0 &= H \\
        H_{n+1} &= H_n + (H_n^2-H_n)(\mathrm{Id}_{L^2(X)} - 2H_n),\quad n\geq 0.
    \end{align*}
    A simple induction shows that \(H_n^2-H_n\) and thus \(H_{n+1} -H_n\) as well, has values in \(\Psi^{-2^n}_H(X)\) for every \(n\geq 0\). 
We can then apply Theorem \ref{Theorem: Asymptotic completeness} (it applies identically to families of operators) to \(H_0 + \sum_{n\geq 0}(H_{n+1}-H_n)\) to obtain a continuous map \(H_{\infty} \colon A \times [0;1] \to \Psi^0_H(X)\). Since \(H_n^2 - H_n\) takes values in \(\Psi^{-2^n}_H(X)\) then \(H_{\infty}\) takes values in formal Szegő projections. We thus have
\[H_{\infty} \colon A \times [0;1] \to \FSz(X).\]
By construction, all the \(H_{n}(\cdot,1)\) are constant so we can take \(H_{\infty}(\cdot,1)\) constant as well. Moreover, \(H_{\infty}(\cdot,0) -F\) takes values in \(\Psi^{-\infty}_H(X)\). We can then consider the convex homotopy between \(F\) and \(H_{\infty}(\cdot,0)\), it takes values in the space \(\FSz(X)\). Concatenating with the homotopy given by \(H_{\infty}\) we have found a homotopy between \(F\) and a constant map. Applying this to \(\mathrm{Id}_{\FSz(X)} \colon \FSz(X)\to \FSz(X)\) we have shown that \(\FSz(X)\) is contractible.
\end{proof}

\section{Topology of the space of Szegő projections with fixed complex structure}\label{Section: Topology Szegő fixed complex structure}

Let \(X\) be a compact manifold with contact distribution \(H\), \(J\in \mathrm{End}(H)\) a complex structure compatible with the symplectic forms. Let \(\Sz(X;J)\) be the subset of Szegő projections whose principal symbol is the ground state projection corresponding to \(J\):
\[s_J\colon (x,\xi,\eta) \mapsto 2^{n}\exp\left(-\frac{\mathrm{d}_x\theta(J_x\xi,\xi)}{\eta}\right).\]

 \(S_0\in \mathrm{Sz}(M;J)\) be a fixed Szegő projection. For any other \(S\in \mathrm{Sz}(M;J)\), \[S-S_0\in \Psi_H^{-1}(X)\subset \mathcal{K}(L^2(X)),\]
    as the principal symbols coincide. To simplify the notations, in the following \(L^2(X)\) will be denoted by \(\mathcal{H}\). Consider the orthogonal decomposition of \(\mathcal{H}\) into the kernel and image of \(S_0\), denoted by \(\mathcal{H}^-\) and \(\mathcal{H}^+\) respectively.
    \[\mathcal{H}^+=\mathrm{im}(S_0) \quad \mathcal{H}^-=\ker(S_0)\quad \mathcal{H}\cong \mathcal{H}^+\oplus\mathcal{H^-}\]
    Both summands are infinite dimensional. The Szegő projection \(S_0\) preserves the smooth sections, thus \(\mathcal{H^\pm}\) admit orthonormal bases \((e_i^\pm)_{i\in \mathbb{N}}\) of smooth functions. For each \(N\in \mathbb{N}\) define the truncated spaces \[\mathcal{H}^+_N:=\mathrm{span}_{\mathbb{C}}\{e^+_1,..,e^+_N\} \quad \mathcal{H}^-_N:=\mathrm{span}_{\mathbb{C}}\{e^-_1,..e^-_N\} \quad \mathcal{H}_N=\mathcal{H}^+_N\oplus \mathcal{H}^-_N\] and let \(P_N\colon \mathcal{H}\to \mathcal{H}\) denote the orthogonal projection onto \(\mathcal{H}_N\). Since the basis of \(\mathcal{H}_N\) consists of smooth functions and the space of is finite rank, \(P_N\) is a finite rank smoothing operator. The inclusion \(j_N\colon \mathcal{H}_N\hookrightarrow\mathcal{H}\) has an adjoint \(j^*_N\), satisfying
    \begin{equation}\label{Equation:ProjectionIndentities}
    j^*_Nj_N=\mathrm{id}_{\mathcal{H}_N} \quad j_Nj_N^*=P_N \quad j^*_NP_N=j^*_N \quad P_Nj_N=j_N \quad S_0P_N=P_NS_0.
    \end{equation}
    We denote the space of projections on \(\mathcal{H}_N\) by \[\mathcal{P}(\mathcal{H}_N):=\{P\in \mathrm{End}(\mathcal{H}_N)|P=P^2=P^*\},\] and the space of projections with fixed rank \(r\) by \[\mathcal{P}_r(\mathcal{H}_N):=\{P\in \mathcal{P}(\mathcal{H}_N)|\mathrm{rk}(P)=r\},\]endowed with the operator topology. The rank function \(\mathrm{rk}\colon \mathcal{P}(\mathcal{H}_N)\to \{0,..,2N\}\) is locally constant and each fiber \(\mathrm{rk}^{-1}(\{r\})=\mathcal{P}_r(\mathcal{H}_N)\) is open and closed, hence \[\mathcal{P}(\mathcal{H}_N)\cong\bigsqcup_{r=0}^{2N}\mathcal{P}_r(\mathcal{H}_N)\]
    are homeomorphic.
    There is a natural identification of the space of projections of a fixed rank \(r\) and the \(r\)-Grassmannian manifold
    \begin{align*}
        \mathcal{P}_r(\mathcal{H}_N)&\cong\mathrm{Gr}_r(\mathcal{H}_N) \\
         P&\mapsto \mathrm{im}(P)\\
        P_W&\leftmapsto W,
    \end{align*}
    where the second map associates to a subspace \(W\) with \(\dim(W)=r\) the orthogonal projection onto that space and the first map identifies a projection \(P\) with \(\mathrm{rk}(P)=r\) with its image. The first homeomorphism will be denoted by \(\psi^{}_r\) and its inverse by \(\psi^{-1}_r\). In particular, these homeomorphism assemble to a homeomorphism \begin{equation}\label{Equation:GrassmannProj}
\mathcal{P}(\mathcal{H}_N)\overset{\psi }{\longrightarrow}\bigsqcup_{r=0}^{2N}\mathrm{Gr}_r(\mathcal{H}_N) .
    \end{equation}
Through the isomorphism \(u_N\colon\mathbb{C}^{2N}\to \mathcal{H}_N, \quad (z^1,..,z^{2N})\mapsto \sum_{i=1}^N z^ie^-_i+\sum_{i=N+1}^{2N} z^ie^+_i\), we can identify \(\mathrm{Gr}_k(\mathcal{H}_N)\cong \mathrm{Gr}_k(\mathbb{C}^{2N})\). The direct limit of these Grassmannians of \(k\)-planes is a classifying space for the unitary group \(U_k\), i.e.\[\varinjlim_N \mathrm{Gr}_k(\mathbb{C}^{2N})=:\mathrm{Gr}_k(\mathbb{C}^\infty)=:\mathrm{B}U_k.\]
The direct limit \(\varinjlim_k\mathrm{B}U_k=:\mathrm{B}U\) is the infinite classifying space for the unitary groups.   
\begin{mydef}
    For a fixed \(S_0\in \mathrm{Sz}(X,J)\) and integers \(N \in \mathbb{N}, -N\leq k\leq N\), we define the subspace of Szegő projections whose difference with \(S_0\) is supported on \(\mathcal{H}_N\), and the subspace of those whose relative index with respect to \(S_0\) is equal to \(k\):
    \begin{gather*}
        \mathrm{Sz}^N(X,J;S_0):=\{S\in \mathrm{Sz}(X,J) | S-S_0=P_N(S-S_0)P_N\}\\
        \mathrm{Sz}^N_k(X,J;S_0):=\{S\in \mathrm{Sz}^N(X,J;S_0)| \text{R-ind}(S,S_0)=k\}
    \end{gather*}
\end{mydef}

Recall that the relative index \(\RInd(S_0,S)\) is the index of the Fredholm operator \(S_0S \colon \mathrm{im}(S) \to \mathrm{im}(S_0)\).

\begin{lem}
    Compressing a Szegő projection onto \(\mathcal{H}_N\) induces homeomorphisms
    \[\mathrm{Sz}^N(X,J;S_0)\cong \bigsqcup_{k=0}^{2N}\mathrm{Gr}_k(\mathcal{H}_N)\quad \mathrm{Sz}^N_k(X,J;S_0)\cong \mathrm{Gr}_{N+k}(\mathcal{H}_N) \quad -N\leq k \leq N.\]
\end{lem}
\begin{proof}
    The first statement follows from \cite{EpsteinMelroseContactdegree}.
    We decompose \(\mathcal{H}\cong \mathcal{H}_N\oplus \mathcal{H}_N^\perp\) and denote as before \(j_N \colon \mathcal{H}_N \to \mathcal{H}\) the inclusion map. We define the maps 
    \begin{equation} \label{E:SztoP}
    \phi_N\colon \mathrm{Sz}^N(X,J;S_0)\to \mathcal{P}(\mathcal{H}_N)\quad S\mapsto j^*_NSj_N
    \end{equation}
    and 
    \begin{equation} \label{E:PtoSz}  
   \phi^{-1}_N\colon \mathcal{P}(\mathcal{H}_N)\to \mathrm{Sz}^N(X,J;S_0) \quad P\mapsto S_0+j_N(P-j_N^*S_0j_N)j_N^*.  
   \end{equation}
    Both maps are well defined. Indeed, since \(S_0+j_N(P-j_N^*S_0j_N)j_N^*\) differs from \(S_0\) be a smoothing operator, its principal symbol is \(s_J\). Moreover,
    \begin{align*}
        \left(S_0+j_N(P-j_N^*S_0j_N)j_N^*\right)^2& = S_0^2 + \underbrace{(j_N(P-j_N^*S_0j_N)j_N^*)^2}_{=:\mathrm{I}}\\
        & \quad +\underbrace{ j_N(P-j_N^*S_0j_N)j_N^* S_0 +  S_0 j_N(P-j_N^*S_0j_N)j_N^*}_{=:\mathrm{II}} .
    \end{align*}
Using the identities \ref{Equation:ProjectionIndentities}, the first term expands as 
\begin{align*}
    \mathrm{I}&=j_NPj_N^*-j_NPj_N^*S_0P_N-P_NS_0j_NPj_N^*+j^*_Nj_NS_0j^*_Nj_N\\
    &=j_NPj_N^*-j_NPj_N^*S_0-S_0j_NPj_N^*+j^*_Nj_NS_0j^*_Nj_N
\end{align*}
and the second one as
\begin{align*}
    \mathrm{II}&=S_0j_NPj_N^*-j^*_Nj_NS_0j^*_Nj_N+j_NPj_N^*S_0-j^*_Nj_NS_0j^*_Nj_N.\\
\end{align*}
Hence, we obtain
\begin{align*}
    \left(S_0+j_N(P-j_N^*S_0j_N)j_N^*\right)^2=S_0+j_N(P-j_N^*S_0j_N)j_N^*,
\end{align*}
and \(\phi^{-1}_N\) is well defined.
The map \(\phi_N\) is well defined as well, since \begin{gather*}(j^*_NSj_N)^*=j^*_NS^*(j_N^*)^*=j^*_NSj_N\\j^*_NSj_Nj^*_NSj_N=j_N^*S^2j_N=j^*_NSj_N.\end{gather*}
   The following computations show that these maps are indeed mutual inverses:
    \begin{align*}
        \phi^{-1}_N(\phi_N(S))&=\phi^{-1}_N(j_N^*Sj_N)\\
        &=S_0+j_N(j^*_NSj_N-j_N^*S_0j_N)j^*_N\\
        &=S_0+P_N(S-S_0)P_N\\
        &=S,
    \end{align*}
    \begin{align*}
        \phi_N(\phi_N^{-1}(P))&=\phi_N(S_0+j_N(P-j^*_NSj_N)j^*_N)\\
        &=j^*_NSj_N+j^*_Nj_N(P-j_N^*Sj_N)j^*_Nj_N\\
        &=j^*_NSj_N+P-j_N^*Sj_N\\
        &=P.
    \end{align*}
Continuity of the first map follows from the fact, that the Fréchet topology of the Heisenberg-calculus controls the operator norm, and the second is continuous in the Fréchet topology, since it is the linear combination of fixed smooth rank one kernels.
Combining Equation \ref{E:PtoSz} and Equation \ref{E:SztoP} respectively with the homeomorphism from Equation \ref{Equation:GrassmannProj} and its inverse proves the first homeomorphism in the lemma.
\begin{equation*}\label{Equation:SztoGrass}
    \Phi_N=\psi\circ\phi_N\colon \mathrm{Sz}^N(X,J;S_0)\to \bigsqcup_{k=0}^{2N}\mathrm{Gr}_k(\mathcal{H}_N) \quad S\mapsto \mathrm{im}(j^*_NSj_N)=\mathrm{im}(S)\cap\mathcal{H}_N\
\end{equation*}

\begin{equation*}\label{Equation:GrasstoSz}
    \Phi^{-1}_N=\phi_N^{-1}\circ \psi^{-1}\colon\bigsqcup_{k=0}^{2N}\mathrm{Gr}_k(\mathcal{H}_N)\to\mathrm{Sz}^N(X,J;S_0)  \quad W\mapsto S_0+j_N(P_W-j_N^*S_0j_N)j_N^*\
\end{equation*}
To prove the second homeomorphism define \(\mathcal{H}^+_{>N}=\mathcal{H}^+\cap \mathcal{H}_N^\perp\) and decompose \(\mathrm{im}(S_0)=\mathrm{im}(P_N)\oplus\mathcal{H}^\perp_{>N}\) and \(\mathrm{im}(S)=\mathrm{im}(j^*_NSj_N)\oplus\mathcal{H}^\perp_{>N}\). In this decomposition it is apparent, that the relative index of \(S\) and \(S_0\) is given by the Fredholm index of the projection from \(\mathrm{im}(j^*_NSj_N)\) to \(\mathrm{im}(P_N^+)\). Since, both spaces are finite dimensional, the index is just the difference of their dimensions, or more explicitly \[\text{R-ind}(S,S_0)=\dim \big(\mathrm{im}(j^*_NSj_N)\big)-\dim \big(\mathrm{im}(P^+_N)=r-N,\]
where \(r=\mathrm{rk}(j_N^*Sj_N)\). Thus, \(j^*_NSj_N\) has rank \(r=N+k\) and thus is an element of \(\mathrm{Gr}_{N+k}(\mathcal{H}_N)\) under the isomorphism \ref{Equation:SztoGrass}.

\end{proof}

\begin{lem}\label{Lemma:HomotopyofFamilies}
    Let \(Y\) be a compact Hausdorff space and let \(f\colon Y\to \mathrm{Sz}(X,J)\) be continuous. Let \(A\subset Y\) be a closed subset. There exists an integer \(N\in \mathbb{N}\) such that if \(f(A)\subset \mathrm{Sz}^{N}(X,J;S_0)\). Then there exists a continuous homotopy \[F\colon Y\times [0,1]\to \mathrm{Sz}(X,J),\]
    such that \[F(y,0)=f(y)\quad F(Y,1)\subset\mathrm{Sz}^N(X,J;S_0) \quad F(a,t)=f(a)\]
    for all \(y\in Y,a\in A\). 
\end{lem}

\begin{proof}
In the following we will denote \(S_y=f(y)\) and think of \(f(Y)=(S_y)_{y\in Y}\) as a continuous family of Szegő projections. Define the continuous map \[g\colon Y\to \mathcal{K}(\mathcal{H}), \quad y\mapsto S_y-S_0.\]
We denote \(K_y=g(y)=S_y-S_0\) and see \(g(Y)=(K_y)_{y\in Y}\) as a continuous family of compact operators. 
 By construction \(P_NS_0=S_0P_N\) and \(\lim_{N\to \infty}P_N=\mathrm{id}_\mathcal{H}\) in the strong topology, hence \begin{equation}
        \lim_{n\to \infty}\sup_{y\in Y}\|K_y-P_NK_yP_N\|=0
    \end{equation}
Choose \(N\in \mathbb{N}\) big enough such that \(\sup_{y\in Y}\|K_y-P_NK_yP_N\|< \frac{1}{4}\) and define the operator family \[\tilde{S}_{(y,t)}:=S_0+(1-t)K_y+tP_NK_yP_N\quad y\in Y,t\in [0,1].\]
    The family \((\tilde{S}_{(y,t)})_{Y\times [0,1]}\) consists of self-adjoint operators. Since the second summand is in \(\Psi^{-1}_H(X)\) and the third is in \(\Psi^{-\infty}_H(X)\) it is a subset of \( \Psi^0_H(X)\) and \(\sigma^0_H(\tilde{S}_{(y,t)})=s^J_0\) for all \((y,t)\in Y\times [0,1]\). Moreover,
    \[\|\tilde{S}_{(y,t)}-S_y\|= t\|K_y-P_NK_yP_N\|<\frac{1}{4}.\]
    Since \(S_y=S_y^*=S^2_y\) for all \(y\in Y\), \(\mathrm{Sp}(S_y)=\{0,1\}\) and consequently \[\mathrm{Sp}(\tilde{S}_{(y,t)})\subset[-\frac{1}{4},\frac{1}{4}]\sqcup [\frac{3}{4},\frac{5}{4}].\]
    Using the spectral projection with the contour \(\Gamma=\{|\zeta-1|=\frac{1}{2}\}\) the operator family \[(S_{(y,t)})_{(y,t)\in Y\times[0,1]}:=\Big(\frac{1}{2\pi \mathrm{i}}\int_\Gamma(\zeta-\tilde{S}_{(y,t)})^{-1}\mathrm{d}\zeta\Big)_{(y,t) \in Y\times [0,1]}\]
    is an continuous family of Szegő projections with fixed principal symbol \(\sigma^0_H(S_{(y,t)})=s_J\).
    Define the continuous homotopy \[F\colon Y\times [0,1]\to \mathrm{Sz}(X,J)\quad (y,t)\mapsto F(y,t)=S_{(y,t)}.\] 
    By construction, \(F(y,0)=S_y\). Decompose \(\mathcal{H}\cong \mathcal{H}_N\oplus\mathcal{H}_N^\perp\). With respect to this decomposition \(S_{(y,1)}|_{\mathcal{H}_N^\perp}=S_0|_{\mathcal{H}_N^\perp}\) and thus \[S_{(y,1)}=\begin{bmatrix}
        P_y &0\\
        0& (1-P_N)S_0(1-P_N)
    \end{bmatrix}\quad y\in Y,\]
    where \(P_y=P_NS_{(y,1)}P_N\) denotes the compression to \(\mathcal{H_N}\).
    By construction, \((P_y)_{y\in Y}\) is a family of projections of \(\mathcal{H}_N\).
    Finally, if \(a\in A\), and we took \(f\) such that \(f(A)\subset\mathrm{Sz}^N(X,J;S_0)\), then \(K_a=P_{N}K_aP_{N}\), hence \(\tilde{S}_{(a,t)}=S_a\) for all \(t\in [0,1]\) and thus \(F(a,t)=f(a)\), since the spectral cut acts as the identity on projections.
\end{proof}

Define the direct limit \(\varinjlim_N \mathrm{Sz}^N(X,J;S_0)=\mathrm{Sz}^\infty(X,J;S_0)\). A subset \(C\subset \mathrm{Sz}^\infty(X,J;S_0)\) is closed if and only if \(C\cap \mathrm{Sz}^N(X,J;S_0)\) is closed for every \(N \in \mathbb{N}\). The inclusion \(i\colon \mathrm{Sz}^\infty(X,J;S_0)\to \mathrm{Sz}(X,J)\) is continuous and injective. Therefore, \(\mathrm{Sz}^\infty(X,J;S_0)\) is Hausdorff, as the target is. Since every \(\mathrm{Sz}^N(X,J;S_0)\) is compact, the inclusion into \(\mathrm{Sz}^\infty(X,J;S_0)\) is a topological embedding.
Moreover, every compact set of \(\mathrm{Sz}^\infty(X,J;S_0)\) is contained in some \(\mathrm{Sz}^N(X,J;S_0)\). Hence, every continuous map from a compact space \(f\colon Y\to \mathrm{Sz}^\infty(X,J;S_0)\) factorizes as:
\[\begin{tikzcd}
	{\mathrm{Sz}^N(X,J;S_0)} & {\mathrm{Sz}^\infty(X,J;S_0)} \\
	Y
	\arrow["i_N", hook, from=1-1, to=1-2]
	\arrow["{f_N}", from=2-1, to=1-1]
	\arrow["f"', from=2-1, to=1-2]
\end{tikzcd}\]
for some \(\mathrm{Sz}^N(X,J;S_0)\). We define \(\mathrm{Sz}^\infty_k(X,J;S_0)\) in the same fashion.

\begin{thm}\label{Theorem: Infinity Szego is BU}
    For every \(k\in \mathbb{Z}\) the direct limit \(\mathrm{Sz}^\infty_k(X,J;S_0)\) is homeomorphic to \(\mathrm{B}U\), thus consequently there is a homeomorphism \[\mathrm{Sz}^\infty(X,J;S_0)\cong \mathbb{Z}\times\mathrm{B}U.\]
\end{thm}

\begin{proof}
     For each fixed \(k\), we have observed that \(\mathrm{Sz}^N_k(X,J;S_0)\cong \mathrm{Gr}_{N+k}(\mathcal{H}_N)\). The inclusion \( \mathcal{H}_N\subset \mathcal{H}_N\oplus\mathbb{C}e^+_{N+1}\oplus\mathbb{C}e^+_{N+1}=\mathcal{H}_{N+1}\) induces an inclusion of Grassmannians \[\mathrm{Sz}^N_k(X,J;S_0)\cong\mathrm{Gr}_{k+N}(\mathcal{H}_N)\hookrightarrow \mathrm{Gr}_{k+N+1}(\mathcal{H}_{N+1})\cong \mathrm{Sz}^{N+1}_k(X,J;S_0) \quad P\mapsto P\oplus1\oplus0.\]
    Observe that the rank of \(P\) increases by one after the inclusion and \[\dim \big(\mathrm{im}(P^+_{N+1}|_{\mathrm{im}(P)\oplus \mathbb{C}e_{N+1}})\big)=(r+1)-(N+1)=r-N=\dim\big(\mathrm{im}(P^+_{N}|_{\mathrm{im}(P)})\big)\]
    In particular, for each \(N\) and a fixed \(S_0\), there is a continuous map \[h_N\colon \mathrm{Sz}^N(X,J;S_0)\to \mathbb{Z} \quad S\mapsto \RInd(S,S_0),\] compatible with stabilization
\[\begin{tikzcd}
	\dots & {\mathrm{Sz}^{N}(X,J;S_0)} & {\mathrm{Sz}^{N+1}(X,J;S_0)} & {...} & {\mathrm{Sz}^{\infty}(X,J;S_0)} \\
	&&&& {\mathbb{Z}}
	\arrow[hook, from=1-1, to=1-2]
	\arrow[hook, from=1-2, to=1-3]
	\arrow["{h_N}"', from=1-2, to=2-5]
	\arrow[hook, from=1-3, to=1-4]
	\arrow["{h_{N+1}}", from=1-3, to=2-5]
	\arrow[hook, from=1-4, to=1-5]
	\arrow["h", from=1-5, to=2-5]
\end{tikzcd}\] i.e. each triangle commutes.
There exists therefore a a continuous map 
\[h \colon \mathrm{Sz}^\infty(X,J;S_0)\to \mathbb{Z}.\] The fiber for a fixed integer is given by 
\[h^{-1}(\{k\})\cong \varinjlim_N \mathrm{Sz}^N_k(X,J;S_0)= \Sz^{\infty}(X,J;S_0)\cong \mathrm{B}U.\] 
The last identification follows from the fact that homeomorphisms preserve direct limits of topological spaces. Each fiber is open, closed and path connected. Therefore \(\pi_0(\mathrm{Sz}^\infty(X,J;S_0))=\mathbb{Z}\) and \(\mathrm{Sz}^\infty(X,J;S_0)\cong \bigsqcup_{k\in \mathbb{Z}}\mathrm{Sz}^\infty_k(X,J;S_0)\cong \mathbb{Z}\times \mathrm{B}U\).
\end{proof}

\begin{prop}\label{Proposition: Weak homotopy equivalence}
    The inclusion \(\mathrm{Sz}^\infty(X,J;S_0)\overset{i}{\hookrightarrow}\mathrm{Sz}(X,J)\) is a weak homotopy equivalence.
\end{prop}

\begin{proof}
    
    We will first show, that the inclusion induces a bijection on the path components and after fixing a base point \(S_0\), that the induced map on the homotopy groups is an isomorphism as well. We will abbreviate all the maps induced on path-connected components and homotopy groups by \(i_*\).
    
    The show surjectivity of \(i_*\) on the path components follows from \ref{Lemma:HomotopyofFamilies} with \(Y=\{*\}\) and \(A=\emptyset\). 
    For injectivity, assume \(S,S'\in \mathrm{Sz}^\infty(X,J;S_0)\) are joint by a path \(\gamma\colon [0,1]\to \mathrm{Sz}(X,J)\), i.e. they represent the same class in \(\pi_0(\mathrm{Sz}(X,J))\). Let \(N\) be large enough, such that \(\mathrm{Sz}^{N}(X,J;S_0)\) contains both endpoints, and such that Lemma \ref{Lemma:HomotopyofFamilies} applies to \(Y = [0,1], A = \{0,1\}\). We then get a path \(\gamma_1\colon [0,1]\to \mathrm{Sz}^N(X,J;S_0)\) connecting \(S\) and \(S'\). In particular this also gives a path in \(\Sz^{\infty}(X,J;S_0)\).
    
    To show surjectivity, represent an element in \(\pi_q(\mathrm{Sz}(X,J),S_0)\) by a based map \[f\colon (\mathbb{S}^q,x_0)\to (\mathrm{Sz}(X,J),S_0).\]
    By Lemma \ref{Lemma:HomotopyofFamilies}, choosing \(Y=\mathbb{S}^q\) and \(A=\{x_0\}\) provides and integer \(N_0\) and a homotopy \(F\), with fixing \(\{x_0\}\) and inducing a map \[F(\cdot,1)=:f_1\colon(\mathbb{S}^q,x_0)\to (\mathrm{Sz}^N(X,J;S_0),S_0),\]
    for some \(N\geq N_0\). This map can also be viewed as a map to the direct image \(\mathrm{Sz}^\infty(X,J;S_0)\). As such, it is a preimage for \([f]\), i.e. \(i_*[f_1]=[f]\in \pi_q(\mathrm{Sz}(X,J),S_0)\). Therefore, the induced map \(i_*\) is surjective.
    To show injectivity, suppose a based map \[f\colon (\mathbb{S}^q,x_0)\to (\mathrm{Sz}^\infty(X,J;S_0),S_0)\]
    becomes null-homotopic after post composing with \(i\), i.e. \([i\circ f]=0\) in the set \(\pi_q(\mathrm{Sz}(X,J),S_0)\). The map \(f\) factors continuously through some \(\mathrm{Sz}^{N_0}(X,J;S_0)\) for \(N_0\) large enough, since \(\mathbb{S}^q\) is compact. A null-homotopic map gives an extension to the closed disc \[\tilde{f}\colon \mathbb{D}^{q+1}\to \mathrm{Sz}(X,J), \quad \tilde{f}|_{\partial \mathbb{D}^{q+1}}=i\circ f.\]
    Using again Lemma \ref{Lemma:HomotopyofFamilies} for \(Y=\mathbb{D}^{q+1}\) and \(A=\partial\mathbb{D}^{q+1}\) provides, for \(N\geq N_0\) big enough, a homotopy \(\tilde{F}\) and a continuous map \[\widetilde{F}(\cdot,1)=:\tilde{f}_1\colon\mathbb{D}^{q+1}\to \mathrm{Sz}^N(X,J;S_0)\quad \tilde{f}_1|_{\partial \mathbb{D}^{q+1}}=f.\]
    Contracting the disc \(\mathbb{D}^{q+1}\) to the base point \(\{x_0\}\) on the boundary provides the desired null homotopy in the direct limit \(\mathrm{Sz}^\infty(X,J;S_0)\). This provides the injectivity. Consequently,
    \begin{gather*}i_*\colon\pi_0(\mathrm{Sz}^\infty(X,J;S_0))\overset{\cong}{\longrightarrow} \pi_0(\mathrm{Sz}(X,J))\\ i_*\colon\pi_q(\mathrm{Sz}^\infty(X,J;S_0),S_0)\overset{\cong}{\longrightarrow} \pi_q(\mathrm{Sz}(X,J),S_0)\end{gather*}
    and the inclusion \(i\) is a weak homotopy equivalence.
\end{proof}

\begin{rem}
    In the previous proof, if \(S_0' \in \Sz^{\infty}(X,J;S_0)\) is any element then
    \[\Sz^{\infty}(X,J;S_0) = \Sz^{\infty}(X,J;S_0').\]
    In particular the results don't depend on the fact that we choose \(S_0\) as base-point of \(\Sz^{\infty}(X,J;S_0)\). 
\end{rem}

\begin{cor}
     Let \(X\) be a compact contact manifold with contact distribution \(H\), \(J\in \mathcal{J}(H)\) a complex structure compatible with the symplectic forms. The space \(\Sz(X;J)\) is weakly homotopy equivalent to \(\mathbb{Z}\times \mathrm{BU}\). In particular we get:
    \[\pi_{q}(\Sz(X;J),S_0) \cong \begin{cases}
        \mathbb{Z}, \quad q = 2j \\
        0, \quad q = 2j+1.
    \end{cases}\]
\end{cor}

\section{Topology of the space of all Szegő projections}\label{Section: Topology space Szegő projections}

\begin{lem}
    Let \(X\) be a compact contact manifold with contact distribution \(H\). Let \(J,J' \in \mathcal{J}(H)\) be two compatible complex structures. The spaces \(\Sz(M,J)\) and \(\Sz(M,J')\) are homeomorphic.
\end{lem}

\begin{proof}
    Let \(S_J,S_{J'}\in \mathrm{Sz}(X)\) be Szegő projections with respective principal symbols \(s_J\) and \(s_{J'}\). Define the order zero operator \(S_{J,J'}:=S_JS_{J'}+(I-S_J)(I-S_{J'})\). This operator satisfies the following identities: \[S_{J,J'}^*=S_{J',J}\quad S_{J,J'}^*S_{J,J'}=S_{J,J'}S_{J,J'}^*=I-(S_J-S_{J'})^2 \quad S_{J,J'}S_{J'}=S_JS_{J,J'}=S_JS_{J'}.\]
    To ease the notation, we further define \(K_{J,J'}:=K_{J',J}:=I-(S_J-S_{J'})^2\). This operator is non-negative, self-adjoint and commutes with both \(S_J\) and \(S_{J'}\).
    In particular, if \(S_J,S_{J'}\in \mathrm{Sz}(X)\) are close in the norm topology, i.e. \(\|S_J-S_{J'}\|<1\). The operator \(K_{J,J'}\) is then positive so we can define the operator \(U_{J,J'}:=S_{J,J'}K_{J,J'}^{-\frac{1}{2}}\in \Psi^0_H(X)\), which is a pseudodifferential operator due to Theorem \ref{Theorem: Holomorphic functional calculus}. Moreover, they satisfy the following identities:
    \[U_{J,J'}^*=U_{J',J} \quad U_{J,J'}^*U_{J,J'}=U_{J,J'}U_{J,J'}^*=I\]
    The operators \(U_{J,J'}\) intertwine \(S_J\) and \(S_{J'}\) in the sense that 
    \begin{align*}
        U_{J,J'}S_{J'}&=S_{J,J'}K_{J,J'}^{-\frac{1}{2}}S_{J'}\\
        &=S_{J,J'}S_{J'}K_{J,J'}^{-\frac{1}{2}}\\
        &=S_JS_{J,J'}K_{J,J'}^{-\frac{1}{2}}\\
        &=S_JU_{J,J'}.
    \end{align*}
    We define the conjugation homomorphism 
    \begin{align*}
        \kappa_{J,J'}\colon\Psi_H^0(X)&\to \Psi^0_H(X) \\
        P&\mapsto U_{J,J'}PU_{J,J'}^*.
    \end{align*} 
    This map is invertible with inverse \(\kappa_{J',J}\), and continuous with respect to the Fréchet-topology of \(\Psi^0_H(X)\). In particular, it restricts to a homeomorphism \[\kappa_{J,J'}\colon\mathrm{Sz}(X;J')\overset{\cong}{\longrightarrow}\mathrm{Sz}(X;J)\] by the intertwining property above. 
    Consider now any two Szegő projections \(S_J\) and \(S_{J'}\) without the assumption on the norm of their difference. Without loss of generality, we can assume that their relative index vanishes. This means that they lie in the same connected component of \(\Sz(X)\). There is thus a continuous path \(\Gamma\colon [0,1]\to \mathrm{Sz}(X)\quad t\mapsto \Gamma(t)=:S_t\) connecting \(S_J\) to \(S_{J'}\) and lifting a continous path \(\gamma\colon [0,1]\to \mathcal{J}(H)\) connecting \(J\) and \(J'\). The image \(\Gamma([0,1])\subset \mathrm{Sz}(X)\) is compact, hence there is a refinement \((0=t_0\leq t_1\leq...\leq t_N=1)\), such that \(\|S_{{t_k}}-S_{{t_{k-1}}}\|<1 \) for \(k \in \{1,..,N\}\). There are thus homeomorphisms \[\kappa_{J_{t_{k}},J_{t_{k-1}}}\colon\mathrm{Sz}(X;J_{t_{k-1}})\to \mathrm{Sz}(X;J_{t_{k}}).\] The compositions of these maps \[\kappa_{J,J_{t_{N-1}}}\circ\kappa_{J_{t_{N-1}},J_{t_{N-2}}}\circ ...\circ \kappa_{J_{t_{1}},J'}\colon \mathrm{Sz}(X;J')\to \mathrm{Sz}(X;J) \] constitutes the desired homeomorphism.
\end{proof}

\begin{thm}\label{Theorem: Fibration Szego}
    Let \(X\) be a compact contact manifold with contact distribution \(H\). The principal symbol map \(\Sz(X) \to \mathcal{J}(H)\) is a fiber bundle with fiber \(\Sz(X,J), J\in \mathcal{J}(H)\).
\end{thm}
\begin{proof}
    Let \(J_0\in \mathcal{J}(H)\) be a fixed almost complex structure and let \(S_0\in \mathrm{Sz}(X;J_0)\). Let \(U\subset\mathcal{J}(H)\) be an open neighborhood containing \(J_0\). For \(J\in U \) lift the symbol \(s_{J_0}-s_J:=a_{J}\) to an operator \(A_{J_0,J}\), such that \[\sigma_H^0(A_{J})=s_{J_0}\quad A_{J_0}=S_{0}\] with \(\|A_J-S_0\|<\epsilon\) for \(J\) close enough to \(J_0\). A spectral cut as above provides a continuous family \((S_J)_{J\in U}\), such that \(S_J\in \mathrm{Sz}(X;J)\) and \(S_{J_0}=S_0\). Without loss of generality, we can assume \(\|S_J-S_0\|<1\), by shrinking the neighborhood \(U\subset\mathcal{J}(H)\). The same construction as in the lemma above provides homeomorphisms \(\kappa_{J,J_0}\colon \mathrm{Sz}(X;J_0)\to \mathrm{Sz}(X;J), J \in U\). Denote by \(\mathcal{U}:= \{S \in \Sz(X)|\sigma^0_H(S) = s_J, J\in U\}\). The map 
    \begin{align*}
        \kappa_{\bullet,J_0}\colon \mathrm{Sz}(X;J_0)\times U&\to \mathcal{U} \\ 
        (S,J)&\mapsto U_{J,J_0}SU_{J,J_0}^*
    \end{align*}
    is a homeomorphism and thus a local trivialization of the bundle.
\end{proof}

\begin{cor}\label{Corollary: Homotopy equivalence fiber}
    Let \(X\) be a compact contact manifold with contact distribution \(H\). Let us fix \(J \in \mathcal{J}(H)\). The inclusion \(\Sz(M,J) \hookrightarrow \Sz(M)\) is a homotopy equivalence.
\end{cor}

\begin{proof}
    From Theorem \ref{Theorem: Fibration Szego}, we obtain a fibration \(\mathrm{Sz}(X;J_0)\hookrightarrow \mathrm{Sz}(X) \twoheadrightarrow\mathcal{J}(H)\). The base space is contractible, thus the fiber inclusion is a homotopy equivalence. 
\end{proof}

\begin{thm}\label{Thm:Full topology Szegő}
    Let \(X\) be a compact manifold with contact distribution \(H\), \(J\in \mathrm{End}(H)\) a complex structure compatible with the symplectic forms. The inclusion \(\Sz(X;J) \hookrightarrow \Sz(X)\) is a homotopy equivalence. Consequently
    \[\pi_{k}(\Sz(X)) \cong \begin{cases}
        \mathbb{Z}, \quad k = 2j \\
        0, \quad k = 2j+1.
    \end{cases}\]
\end{thm}

\begin{proof}
    Let us fix \(S_0 \in \Sz(X)\) and denote by \(J \in \mathcal{J}(H)\) the complex structure corresponding to its principal symbol. The composition
    \[\Sz^{\infty}(X,J;S_0) \hookrightarrow \Sz(X,J) \hookrightarrow \Sz(X),\]
    is a weak homotopy equivalence by composition. The first arrow is a weak homotopy equivalence by Proposition \ref{Proposition: Weak homotopy equivalence}, the second is a (strong hence weak) homotopy equivalence by Corollary \ref{Corollary: Homotopy equivalence fiber}. By Theorem \ref{Theorem: Infinity Szego is BU} the first space is homeomorphic to \(\mathbb{Z} \times BU\). The latter space has even homotopy groups isomorphic to \(\mathbb{Z}\) and odd ones vanishing. We thus get the theorem.
\end{proof}

\section*{Acknowledgement}
The authors want to thank Magnus Goffeng, Ada Masters and Jean-Marie Lescure for helpful disussions.

\section*{Use of AI}
The authors declare that no AI was used at any stage of this project.

\bibliographystyle{plain}
\bibliography{Ref}

\end{document}